\documentclass[reqno,11pt,a4paper]{amsart}
\usepackage{amsmath,amsfonts,amsthm,amssymb}
\usepackage[T1]{fontenc}
\usepackage{lmodern}
\usepackage[style=numeric,sorting=nyt]{biblatex}
\usepackage{indentfirst,bm,mathtools}
\usepackage{tikz}
\usepackage{fancyhdr}
\usepackage[colorlinks=true]{hyperref}
\usepackage{cleveref}
\usepackage{microtype}
\usepackage[hmargin=1.30in,vmargin=1.10in,includehead,headheight=15pt]{geometry}
\usetikzlibrary{arrows.meta,calc,positioning}
\hypersetup{pdftitle={Positive Liouville Entropy near the Round Two-Sphere},pdfauthor={Fei Liu, Xiaokai Liu, Ra\'ul Ures and Yinghan Zhang}}
\newtheorem{theorem}{Theorem}[section]

\newtheorem{lemma}[theorem]{Lemma}
\theoremstyle{remark}

\newtheoremstyle{myproblemstyle}{\topsep}{\topsep}{\itshape}{}{\bfseries}{}{ }{\thmname{#1}\thmnote{ #3}}
\theoremstyle{myproblemstyle}
\newtheorem{myproblem}{Problem}

\numberwithin{equation}{section}

\DeclareMathOperator{\supp}{supp}

\DeclareMathOperator{\Id}{Id}
\begin{document}
\title{Positive Liouville Entropy near the Round Two-Sphere}
\author{Fei Liu}
\address{College of Mathematics and Systems Science, Shandong University of Science and Technology, Qingdao, 266590, China}
\email{liufei@math.pku.edu.cn}
\author{Xiaokai Liu}
\address{Department of Mathematics, Southern University of Science and Technology, Shenzhen, 518055, China}
\email{liuxk2024@mail.sustech.edu.cn}
\thanks{Corresponding author: Xiaokai Liu.}
\author{Ra\'ul Ures}
\address{Department of Mathematics and Shenzhen International Center for Mathematics, Southern University of Science and Technology, Shenzhen, 518055, China}
\email{ures@sustech.edu.cn}
\author{Yinghan Zhang}
\address{College of Mathematics and Systems Science, Shandong University of Science and Technology, Qingdao, 266590, China}
\email{zhangyinghan007@126.com}
\begin{abstract}
    We prove that every $C^{\infty}$ neighborhood of the standard metric of constant Gaussian curvature $1$ on the two-sphere contains a smooth Riemannian metric, which is conformal to the standard metric, has strictly positive Gaussian curvature, and has a geodesic flow with positive Liouville entropy.
\end{abstract}
\maketitle

\section{Introduction}\label{sec:introduction}
It is well known that the geodesic flow of the standard metric $g_0$ of constant Gaussian curvature $1$ on the two-sphere $S^{2}$ has zero topological and Liouville entropies. Donnay constructed smooth metrics on $S^2$ whose geodesic flows have positive Liouville entropy \cite{Donnay1988}, although his construction relies on regions of negative curvature. Later, Knieper and Weiss constructed metrics of strictly positive Gaussian curvature arbitrarily $C^\infty$-close to $g_0$ whose geodesic flows have positive topological entropy \cite{KnieperWeiss1994}. In 2002, Knieper and Weiss asked whether $S^2$ admits a smooth metric of positive curvature whose geodesic flow is ergodic or has positive Liouville entropy \cite{KnieperWeiss2002}. They highlighted the difficulty of this problem at that time: ``At present, this problem seems intractable.'' The question concerning positive Liouville entropy was subsequently recorded by Hasselblatt \cite[Question~14.3]{Hasselblatt2007} and Wilkinson \cite[Section~1.2.3]{Wilkinson2026}. Burns and Matveev discuss the related question of ergodicity in positive curvature and draw particular attention to metrics close to $g_0$ \cite[Question~8.1.1]{BurnsMatveev2021}.

To get positive Liouville entropy near $g_0$, we seek a metric perturbation whose local return map has positive entropy with respect to the induced area on an invariant disk. We know that every unit-speed geodesic on $(S^2,g_0)$ has a minimal period of $2\pi$, so the first return map on a sufficiently small disk $\Sigma\subset S_{g_0}^{\ast}S^2$ transverse to the lift of an oriented great circle is the identity map and the return time is constantly $2\pi$. Herman conjectured that the identity on a disk can be approximated in the $C^\infty$ topology by area-preserving diffeomorphisms with positive metric entropy \cite[Conjecture~4.2]{Herman1998}. Later, Berger and Turaev proved this conjecture for the disk as part of a more general theorem: every smooth area-preserving surface diffeomorphism with a nonhyperbolic periodic point admits such approximations \cite[Theorem~A]{BT2019}. Burago, Chen, and Ivanov showed that small symplectic perturbations of local Poincar\'e maps can be realized by perturbing the Hamiltonian. They used this realization theorem to construct Hamiltonian systems with positive metric entropy arbitrarily $C^\infty$-close to a given completely integrable system with at least two degrees of freedom \cite{BCI2023}. For geodesic flows, they observed that the perturbation can be made within the class of Finsler metrics, but they left the Riemannian case open.

For the standard sphere, we show that a conformal perturbation of $g_0$ suffices to realize a local return map with positive metric entropy. This leads to the following theorem on the Liouville entropy.

\begin{theorem}\label{thm:A}
    Let $g_0$ be the standard metric of constant Gaussian curvature $1$ on $S^2$. Then for every $C^\infty$ neighborhood $\mathcal U$ of $g_0$, there exists a smooth Riemannian metric $g\in\mathcal U$ which is conformal to $g_0$, such that
    \begin{displaymath}
        K_g>0, \qquad h_{\mu_g}(\phi_g^1)>0,
    \end{displaymath}
    where $\mu_g$ is normalized Liouville measure and $\phi_g^t$ is the unit-speed geodesic flow.
\end{theorem}

The idea is motivated by the following problem of Berger \cite[Problem~2.18]{Berger2026}.

\begin{myproblem}[2.18]
    Show that an integrable surface geodesic flow can be perturbed to display a positive metric entropy.
\end{myproblem}

Our proof relies on the explicit geometry of $(S^2,g_0)$ where each geodesic is periodic. The key step is \Cref{sec:realization}, which shows that every symplectic map sufficiently $C^\infty$-close to the identity can be realized as the first return map of a conformal perturbation of $g_0$ on a smaller section disk. Its proof uses Hamilton's Nash--Moser theorem for exact sequences \cite[Part~III, Theorem~3.1.1]{Hamilton1982}. The disk theorem of Berger and Turaev \cite[Theorem~A]{BT2019} then provides a map with positive metric entropy on an invariant disk to be realized as the first return map. By Abramov's formula \cite{Abramov1959}, the geodesic flow has positive entropy on the saturation of this disk. Since the saturation has positive Liouville measure, the full geodesic flow has positive Liouville entropy. The realizing metric can be chosen conformal and arbitrarily $C^\infty$-close to $g_0$, so its Gaussian curvature remains strictly positive.

In a forthcoming paper, we will treat Berger's Problem~2.18 in the more general case.

The outline of the paper is as follows. Section~\ref{sec:geometry} introduces the geometric and symplectic setting. Section~\ref{sec:linear} expresses the first variation of the return map as a Hamiltonian vector field generated by a weighted geodesic integral and proves the estimates needed to invert this integral locally. Section~\ref{sec:realization} uses these estimates to realize a given symplectic map as a return map on a smaller disk. Section~\ref{sec:entropy} applies this result to a disk map with positive entropy and completes the proof of Theorem~\ref{thm:A}.
\bigskip

\noindent\textbf{Disclosure of AI assistance.} 
The proof strategy was motivated by Berger's conjecture on perturbations
of integrable geodesic flows and by the Berger--Turaev theorem on
positive-entropy perturbations of the identity on a disk. It is based
on the correspondence
\[
  a \longmapsto g_a = e^{2a\chi}g_0 \longmapsto P_a,
\]
where $P_a$ denotes the first return map of the geodesic flow of $g_a$.
Given a symplectic map $f$ sufficiently close to the identity on a disk
$D$ in a transverse section, the realization problem reduces to finding
a conformal parameter $a$ that satisfies the nonlinear equation
\[
  P_a|_U = f|_U
\]
on a smaller disk $U \subset D$.

Once this strategy had been established, ChatGPT suggested applying
the Nash--Moser theorem to solve the equation. The authors carried out the analysis in \Cref{sec:linear} and \Cref{lem:tame-inverse} to establish the hypotheses needed for that application of this theorem and completed the proof of \Cref{thm:realization}.

AI also assisted with literature searches, proofreading, and revisions to the wording and style of the manuscript. The authors take full responsibility for the contents and the references of the manuscript.

\section{The Standard Sphere and Local Return Map}\label{sec:geometry}

Let $\pi:T^{\ast}S^2\to S^2$ be the projection from the cotangent bundle,  let $\lambda$ be the canonical one-form, and let $\omega=\mathrm{d}\lambda$. We define the Hamiltonian vector field $X_H$ by $\iota_{X_H}\omega=-\mathrm{d}H$.

For a smooth metric $g$, let $H_g(x,\bm p)=\frac{1}{2}g_x^{-1}(\bm p,\bm p)$ be the geodesic Hamiltonian, and let $S_g^{\ast}S^{2}=H_g^{-1}(1/2)$ be its unit cotangent bundle. Here, $g_x^{-1}$ is the dual metric on $T_x^{\ast}S^2$. Denote the restriction of $\lambda$ to the unit cotangent bundle by $\alpha_g$. This is a contact form on $S_g^{\ast}S^2$, and $X_{H_g}$ restricted to $S_g^{\ast}S^2$ is the Reeb vector field for $\alpha_g$. Denote the Reeb flow by $\phi_g^t$. Under the duality induced by $g$, the Reeb flow $\phi_g^t$ corresponds to the geodesic flow on the unit tangent bundle. The projected curve $t\mapsto\pi(\phi_g^t(x,\bm p))$ is a geodesic. The normalized Liouville measure is given by
\begin{equation}\label{eq:liouville}
    \mathrm{d}\mu_g=V_g^{-1}\alpha_g\wedge \mathrm{d}\alpha_g, \qquad V_g=\int_{S_g^{\ast}S^2}\alpha_g\wedge \mathrm{d}\alpha_g.
\end{equation}
The Liouville entropy $h_{\mu_g}(\phi_g^1)$ used in the article is the Kolmogorov--Sinai entropy of the time-one map.

Fix an oriented equator $\gamma$ of $(S^2,g_0)$ and use Fermi coordinates $(s,y)$ near it, where $s\in\mathbb R/(2\pi\mathbb Z)$ is arclength along $\gamma$ and $y$ is signed normal distance from it. In these coordinates,
\begin{equation}\label{eq:fermi}
    g_0=\mathrm{d}y^2+\cos^2y\,\mathrm{d}s^2,\qquad \gamma(t)=(t,0).
\end{equation}

Choose a small transverse section $\Sigma\subset S_{g_0}^{\ast}S^2$ at $s=0$ with positive velocity in $s$. The coordinates $\bm z=(y,p_y)$ are the Darboux coordinates for the restricted form $\omega_\Sigma=\mathrm{d}\lambda|_\Sigma=\mathrm{d}p_y\wedge \mathrm{d}y$, with the reference point $\bm z_0=(0,0)$. Write $\mathrm{d}\sigma$ for the positive area measure on $\Sigma$ oriented by $\omega_\Sigma$, and $\mathrm{d}A_0$ for the area of the sphere with respect to $g_0$. For a smooth function $f$ on the section, define the vector field $X_f$ by $\iota_{X_f}\omega_\Sigma=-\mathrm{d}f$.

Fix $\delta\in(0,\pi/2)$. Choose a smooth $2\pi$-periodic function $0\le\rho(s)\le 1$ which vanishes near $s=0$ and equals $1$ on $[\delta,2\pi-\delta]$, and a smooth function $0\le\zeta(y)\le 1$ which is compactly supported near $y=0$ and equals $1$ near there. Define $\chi(s,y)=\rho(s)\zeta(y)$ and extend it by zero to the whole sphere.

Given a smooth function $a\in C^{\infty}(S^2)$, we define the conformal metric $g_a$ and its geodesic Hamiltonian $H_a$ by
\begin{equation}\label{eq:metric}
    g_a=e^{2a\chi}g_0,\qquad H_a=e^{-2a\chi}H_0.
\end{equation}
Write $\phi_a^t=\phi_{g_a}^t$ for its geodesic flow. Since $\chi$ vanishes near $s=0$, all metrics $g_a$ agree with $g_0$ there and share the same section $\Sigma$ with its symplectic form $\omega_\Sigma$.

Take a small disk $D$ centered at $\bm z_0$ whose compact closure in contained in $\Sigma$, and fix a sufficiently large integer $K$. When $a=0$, every geodesic starting from $D$ returns to its initial phase point after one period. The return time is $\tau_0=2\pi$ and the return map is $P_0=\Id$. Lift the coordinate $s$ along the orbit with initial value $s=0$. By continuous dependence, the geodesics with respect to $g_a$ starting from $\bm{z}\in D$ stay in the Fermi coordinate neighborhood on a fixed interval $[0,T]$  when $\|a\|_{C^k}$ is sufficiently small. We can choose $a$ such that $T>2\pi$. Since the speed in $s$ is strictly positive $\dot{s}\ge c>0$ with $S(T)>2\pi$, each geodesic reaches $s=2\pi$ at a unique time $\tau_a(\bm z)$ close to $2\pi$. The corresponding phase point is uniformly close to the initial phase point $\bm{z}$ and hence lies in $\Sigma$. It is the first return to because of the strict monotonicity of $s$, and we can define the return map by $P_a(\bm z)=\phi_a^{\tau_a(\bm z)}(\bm z)$, which preserves $\omega_\Sigma$.

By~\cite[Lemma~8]{ChruscielIsenberg1997}, the finite-time flow estimates give tame bounds for the map $a\mapsto[(\bm z,t)\mapsto\phi_a^t(\bm z)]$ with respect to the $C^r$ norms taken in $(\bm z,t)\in\overline D\times[0,T]$, and applying these estimates to the successive variational equations of the flow gives the smooth tame dependency on $a$. Let $s_a(\bm z,t)$ denote the lifted $s$-coordinate along the orbit from $\bm z$, with $s_a(\bm z,0)=0$. Since $\partial_t s_a\ge c>0$, solving $s_a(\bm z,t)=2\pi$ for $t=\tau_a(\bm z)$ gives smooth tame dependence of $\tau_a$ on $a$. The same conclusion for $P_a$ follows by composition with the flow at $t=\tau_a(\bm z)$ \cite[Part~II, Sections~2.3 and~3.2]{Hamilton1982}.

Write $\gamma_a(\bm z,t)=\pi(\phi_a^t(\bm z))$ for the projected geodesic on $S^2$. Since $\dot s>0$, these geodesics can be written as graphs
\begin{equation}\label{eq:graph}
    y=F_a(\bm z,s),\qquad 0<s<2\pi.
\end{equation}

Figure~\ref{fig:geometry} illustrates the projected return segments in lifted $(s,y)$ coordinates. In the shaded strips, $\chi=0$ and $g_a=g_0$.

\begin{figure}[htbp]
    \centering
    \begin{tikzpicture}[>=Stealth,scale=1]
        \fill[gray!18] (0,-1.2) rectangle (.55,1.2);
        \fill[gray!18] (5.45,-1.2) rectangle (6,1.2);
        \draw (0,-1.2) rectangle (6,1.2);
        \draw[dashed] (0,0)--(6,0);
        \draw[blue!65!black,thick,domain=0:6,samples=80] plot (\x,{.55*sin(60*\x)});
        \draw[blue!65!black,thick,domain=0:6,samples=80] plot (\x,{.35*cos(60*\x)});
        \draw[->] (2.1,1.55)--(3.9,1.55) node[midway,above] {$\dot s>0$};
        \node[below] at (0,-1.2) {$s=0$};
        \node[below] at (6,-1.2) {$s=2\pi$};
        \node[above] at (3,-1.18) {Retained Interval};
    \end{tikzpicture}
    \caption{Return Segments}\label{fig:geometry}
\end{figure}

For $\bm h=(h_1,h_2)\in T_{\bm z_0}D$, let $y_\varepsilon(t)$ be the $y$-coordinate of the $g_0$-geodesic starting from $\bm z_0+\varepsilon\bm h$. Along $\gamma$, the normal Jacobi component $j_{\bm h}(t)=\partial_\varepsilon y_\varepsilon(t)\Big|_{\varepsilon=0}$ satisfies
\begin{displaymath}
    j_{\bm h}''+j_{\bm h}=0,\qquad j_{\bm h}(0)=h_1, \qquad j_{\bm h}'(0)=h_2.
\end{displaymath}
Thus $j_{\bm h}(t)=h_1\cos t+h_2\sin t$. Let $T_\varepsilon(s)$ be the time when the perturbed geodesic reaches $s$. Then $F_0(\bm z_0+\varepsilon\bm h,s)=y_\varepsilon(T_\varepsilon(s))$. On $\gamma$ we have $T_0(s)=s$ and $\dot y_0(s)=0$, so the chain rule gives
\begin{displaymath}
    D_{\bm z}F_0(\bm{z}_0,s)[\bm h]=j_{\bm h}(s)+\dot{y}_0(s)\partial_{\varepsilon} T_{\varepsilon}(s)\big|_{\varepsilon=0}=j_{\bm h}(s).
\end{displaymath}

Define the evaluation covector $\bm\ell(s)$ by
\begin{equation}\label{eq:jacobi}
    \bm\ell(s)=D_{\bm z}F_0(\bm z_0,s)=\cos s\,\mathrm{d}z_1+\sin s\,\mathrm{d}z_2,
\end{equation}
so its value on $\bm h\in T_{\bm z_0}D$ is the first-order transverse displacement at $s$.

In the basis $(\mathrm{d}z_1,\mathrm{d}z_2)$, the angle of $\bm\ell(s)$ equals $s$. Set $I=[\delta,2\pi-\delta]$. In these coordinates,
\begin{displaymath}
    \det(\bm\ell(s),\bm\ell'(s))=\det\begin{pmatrix}\cos s&-\sin s\\ \sin s&\cos s\end{pmatrix}=1.
\end{displaymath}

As $\zeta=1$ near $y=0$ and $F_0(\bm z_0,s)=0$, we may shrink $D$ and the parameter neighborhood such that $\zeta(F_a(\bm z,s))=1$ on $D\times I$. As $\rho=1$ on $I$, we have $\chi(s,F_a(\bm z,s))=1$ there. By smooth dependence, $\det(D_{\bm z}F_a,\partial_s D_{\bm z}F_a)$ is uniformly close to $\det(\bm\ell(s),\bm\ell'(s))=1$. For each $\bm z\in D$, choose the continuous angle of $D_{\bm z}F_a(\bm z,s)$ close to $s$ on $I$. Its total change is uniformly close to $2\pi-2\delta>\pi$, so the projective directions $[D_{\bm z}F_a(\bm z,s)]$, $s\in I$, cover $\mathbb{RP}^1$.

As in \cite[Chapter~XVIII]{Hormander2007}, we write $S^m=S^m_{1,0}$ for the symbol class of order $m$. On each compact subset of a coordinate chart, we use the seminorms
\begin{equation}\label{eq:symbol-seminorms}
    |p|_{r,m;N}=\max_{\substack{|\alpha|\le r\\|\beta|\le N}}\sup_{\bm z,\bm\xi}\left(1+|\bm\xi|^2\right)^{(|\beta|-m)/2}\left|\partial_{\bm z}^{\alpha}\partial_{\bm\xi}^{\beta}p(\bm z,\bm\xi)\right|.
\end{equation}
Here, $r,N$ are nonnegative integers, $\alpha,\beta$ are multi-indices, and the supremum is taken over the fixed compact set in $\bm z$ and $\bm\xi\in\mathbb R^2$. A smooth function $p(\bm z,\bm\xi)$ belongs to $S^m$ if these seminorms are finite on every compact coordinate patch for all $r,N$. For an amplitude $q(\bm z,\bm w,\bm\xi)$, $r$ counts the total order of differentiation in $(\bm z,\bm w)$. For a classical pseudodifferential operator $T$ of order $m$, $\sigma_m(T)$ denotes the homogeneous term of degree $m$ in the symbol expansion of $T$.

\section{The Linearized Return Map}\label{sec:linear}
Recall that $\Sigma$ and $D\subset\Sigma$ are the fixed section and disk chosen in Section~\ref{sec:geometry}. For any smooth function $a$ in the parameter neighborhood, the first return map
\begin{displaymath}
    P_a:D\longrightarrow\Sigma, \qquad P_a(\bm z)=\phi_a^{\tau_a(\bm z)}(\bm z),
\end{displaymath}
is a symplectic diffeomorphism onto its image. For a parameter direction $k\in C^\infty(S^2)$, differentiating \eqref{eq:metric} gives the Hamiltonian variation
\begin{displaymath}
    \dot H:=D_aH_a[k]=\frac{\mathrm{d}}{\mathrm{d}\varepsilon}\big|_{\varepsilon=0}H_{a+\varepsilon k}=-2\left((\chi k)\circ\pi\right)H_a.
\end{displaymath}
On the unit cotangent bundle of $g_a$, $H_a=1/2$. Therefore, $\dot{H}=-(\chi k)\circ\pi$. The weighted geodesic integral is
\begin{equation}\label{lin:ray}
    \begin{aligned}
        A_a k(\bm z)&=-\int_0^{\tau_a(\bm z)}\dot H(\phi_a^t(\bm z))\,\mathrm{d}t\\
                    &=\int_0^{\tau_a(\bm z)}\chi(\gamma_a(\bm z,t))k(\gamma_a(\bm z,t))\,\mathrm{d}t, \qquad \bm z\in D.
    \end{aligned}
\end{equation}

\begin{lemma}\label{lin:variation}
    For a parameter direction $k\in C^\infty(S^2)$, write
    \begin{displaymath}
        D_aP_a[k](\bm z)=\frac{\mathrm{d}}{\mathrm{d}\varepsilon}\big|_{\varepsilon=0}P_{a+\varepsilon k}(\bm z)\in T_{P_a(\bm z)}\Sigma.
    \end{displaymath}
    Then
    \begin{equation}\label{lin:variation-eq}
        (\mathrm{d}_{\bm z}P_a)^{-1}\left(D_aP_a[k](\bm z)\right)=X_{-A_a k}(\bm z),\qquad \bm z\in D,
    \end{equation}
    where $\mathrm{d}_{\bm z}P_a:T_{\bm z}\Sigma\to T_{P_a(\bm z)}\Sigma$ is the differential with respect to the initial section point.
\end{lemma}

\begin{proof}
    Denote by $\Phi_a^t$ the Hamiltonian flow of $H_a$ on $T^\ast S^2$. Its restriction to $E_a=H_a^{-1}(1/2)$ is denoted by $\phi_a^t$. Fix $\bm z\in D$ and $\bm v\in T_{\bm z}\Sigma$, and set $T=\tau_a(\bm z)$ and $\bm w=P_a(\bm z)$. With $\bm z$ and $T$ fixed, variation of constants gives
    \begin{displaymath}
        (\mathrm{d}_{\bm z}\Phi_a^T)^{-1}\left(D_a\Phi_a^T[k](\bm z)\right)=\int_0^T(\mathrm{d}_{\bm z}\Phi_a^t)^{-1}X_{\dot H}(\Phi_a^t(\bm z))\,\mathrm{d}t.
    \end{displaymath}
    Pairing this identity with $\bm v$ and using symplecticity and the convention $\iota_{X_{\dot H}}\omega=-\mathrm{d}\dot H$, we obtain
    \begin{displaymath}
        \begin{aligned}
            \omega_{\bm z}\left((\mathrm{d}_{\bm z}\Phi_a^T)^{-1}\left(D_a\Phi_a^T[k](\bm z)\right),\bm v\right)&=\omega_{\bm w}\left(D_a\Phi_a^T[k](\bm z),\mathrm{d}_{\bm z}\Phi_a^T[\bm v]\right)\\
                                                                                                                &=\int_0^T\omega_{\bm z}\left((\mathrm{d}_{\bm z}\Phi_a^t)^{-1}X_{\dot H}(\Phi_a^t(\bm z)),\bm v\right)\,\mathrm{d}t\\
                                                                                                                &=\int_0^T\omega_{\Phi_a^t(\bm z)}\left(X_{\dot H}(\Phi_a^t(\bm z)),\mathrm{d}_{\bm z}\Phi_a^t[\bm v]\right)\,\mathrm{d}t\\
                                                                                                                &=-\int_0^T(\mathrm{d}\dot H)_{\Phi_a^t(\bm z)}\left[\mathrm{d}_{\bm z}\Phi_a^t[\bm v]\right]\,\mathrm{d}t\\
                                                                                                                &=-\int_0^T\mathrm{d}_{\bm z}(\dot H\circ\Phi_a^t)[\bm v]\,\mathrm{d}t.
        \end{aligned}
    \end{displaymath}

    Differentiating \eqref{lin:ray} in the direction $\bm v$ gives
    \begin{displaymath}
        -\mathrm{d}_{\bm z}(A_a k)[\bm v]=\int_0^T\mathrm{d}_{\bm z}(\dot H\circ\Phi_a^t)[\bm v]\,\mathrm{d}t+\dot H(\bm w)\mathrm{d}_{\bm z}\tau_a[\bm v].
    \end{displaymath}
    Since $\chi=0$ near the returning section, $\dot H(\bm w)=0$. Therefore,
    \begin{displaymath}
        \omega_{\bm w}\left(D_a\Phi_a^T[k](\bm z),\mathrm{d}_{\bm z}\Phi_a^T[\bm v]\right)=\mathrm{d}_{\bm z}(A_a k)[\bm v].
    \end{displaymath}

    Differentiation of $P_a(\bm z)=\Phi_a^{\tau_a(\bm z)}(\bm z)$ with respect to $a$ and $\bm z$ gives
    \begin{displaymath}
        \left\{
            \begin{aligned}
                D_aP_a[k](\bm z)&=D_a\Phi_a^T[k](\bm z)+X_{H_a}(\bm w)D_a\tau_a[k](\bm z),\\
                \mathrm{d}_{\bm z}P_a[\bm v]&=\mathrm{d}_{\bm z}\Phi_a^T[\bm v]+X_{H_a}(\bm w)\mathrm{d}_{\bm z}\tau_a[\bm v].
            \end{aligned}
        \right.
    \end{displaymath}
    Note that the section $\Sigma$ is fixed throughout the family of conformal metrics $g_a$. Both $D_aP_a[k](\bm z)$ and $\mathrm{d}_{\bm z}P_a[\bm v]$ belong to $T_{\bm w}\Sigma\subset T_{\bm w}E_a$. By the two preceding identities, the corresponding variations at fixed time $T$ differ from these vectors by multiples of $X_{H_a}(\bm w)$, which lies in the kernel of $\omega|_{T_{\bm w}E_a}$ and will be canceled in the symplectic pairing. Thus,
    \begin{displaymath}
        \begin{aligned}
            \omega_{\bm z}\left((\mathrm{d}_{\bm z}P_a)^{-1}\left(D_aP_a[k](\bm z)\right),\bm v\right)&=\omega_{\bm w}\left(D_aP_a[k](\bm z),\mathrm{d}_{\bm z}P_a[\bm v]\right)\\
                                                                                                      &=\omega_{\bm w}\left(D_a\Phi_a^T[k](\bm z),\mathrm{d}_{\bm z}\Phi_a^T[\bm v]\right)\\
                                                                                                      &=\mathrm{d}_{\bm z}(A_a k)[\bm v]=\omega_{\bm z}(X_{-A_ak}(\bm z),\bm v).
        \end{aligned}
    \end{displaymath}

    This holds for every $\bm v\in T_{\bm z}\Sigma$, proving~\eqref{lin:variation-eq}.
\end{proof}

By Lemma~\ref{lin:variation}, it suffices to solve $A_a k=h$ on a smaller disk in $D$ to prescribe $X_{-h}$ as the pulled-back variation of $P_a$ there. To solve this equation, let $A_a^{\ast}$ denote the adjoint of the weighted geodesic integral \eqref{lin:ray} with respect to the $L^2$ pairings on $D$ and $S^2$. Thus, for any $u\in C_c^\infty(D)$,
\begin{displaymath}
    \int_{S^2} k\,(A_a^{\ast}u)\,\mathrm{d}A_0=\int_D (A_a k)\,u\,\mathrm{d}\sigma,  \qquad k\in C^\infty(S^2).
\end{displaymath}
The normal operator $A_aA_a^{\ast}:C_c^\infty(D)\to C^\infty(D)$ therefore satisfies
\begin{displaymath}
    \int_D (A_aA_a^{\ast}u)\,v\,\mathrm{d}\sigma=\int_{S^2}(A_a^{\ast}u)(A_a^{\ast}v)\,\mathrm{d}A_0,\qquad u,v\in C_c^\infty(D).
\end{displaymath}

Choose $\varepsilon_0>0$ such that the interior of $J=[\varepsilon_0,2\pi-\varepsilon_0]$ contains $I$ and the support of $\rho$. Let $v_a(\bm z,s)>0$ denote the velocity $\mathrm{d}s/\mathrm{d}t$ of $\gamma_a(\bm z,\cdot)$ at $(s,F_a(\bm z,s))$. Substituting $\mathrm{d}t=\mathrm{d}s/v_a(\bm z,s)$ in \eqref{lin:ray} gives
\begin{equation}\label{lin:graph}
    A_a k(\bm z)=\int_J b_a(\bm z,s)k(s,F_a(\bm z,s))\,\mathrm{d}s,\qquad b_a(\bm z,s)=\frac{\chi(s,F_a(\bm z,s))}{v_a(\bm z,s)}.
\end{equation}
Here $\chi$ ensures that $b_a$ vanishes near the endpoints of $J$. Moreover, $\chi(s,F_a(\bm z,s))=1$ on $D\times I$ and the uniform upper bound for $v_a$ gives a uniform lower bound for $b_a$ there. On $J$ we can use $s$ as the flow parameter. The reparametrized vector field on the unit energy level is $X_{H_a}/\dot s$. The finite-time estimates of \Cref{sec:geometry} applied to this equation show that $F_a$ and $v_a$ depend smoothly and tamely on $a$.

The following calculation of the normal operator, as in \cite[Theorem~5.1]{RabieniaHaratbar2019}, also gives the amplitude used in Lemma~\ref{lin:tame-symbols}.

\begin{lemma}\label{lin:normal}
    After shrinking $D$ and the parameter neighborhood if necessary, the normal operator $A_aA_a^{\ast}$ is a classical pseudodifferential operator of order $-1$ on $D$. Its principal symbol satisfies
    \begin{equation}\label{lin:elliptic}
        \sigma_{-1}(A_aA_a^{\ast})(\bm z,\bm\xi)\ge c|\bm\xi|^{-1},\qquad \bm z\in D,\quad \bm\xi\neq 0,
    \end{equation}
    with $c>0$ independent of $a$.
\end{lemma}

\begin{proof}
    Write $\bm L_a(\bm z,s)=D_{\bm z}F_a(\bm z,s)$. By \eqref{eq:jacobi} and smooth dependence, we may take $D$ to be a Euclidean disk and shrink it and the parameter neighborhood so that $\bm L_a(\bm z,\cdot)$ is uniformly close to $\bm\ell$ in $C^1(J)$. In particular, $\det(\bm L_a,\partial_s\bm L_a)$ stays close to $1$ on $D\times J$.

    Since $F_0(\bm z_0,s)=0$ on $J$ and $\zeta=1$ near $0$, we may also assume that $\zeta(F_a)=1$ on $D\times J$. In \eqref{lin:graph} the weight is therefore $b_a=\rho/v_a$, where $\rho=1$ and $v_a$ is uniformly bounded above on $D\times I$. Define
    \begin{displaymath}
        T_a^{\ast}k(\bm z)=\int_J\frac{k(s,F_a(\bm z,s))}{v_a(\bm z,s)}\,\mathrm{d}s,
    \end{displaymath}
    and let $T_a$ be its adjoint with respect to $\mathrm{d}A_0$ on the coordinate strip and $\mathrm{d}\sigma$ on $D$. Then $A_a^{\ast}=\rho T_a$ on the strip and $A_aA_a^{\ast}=T_a^{\ast}\rho^2T_a$. The transform $T_a$ integrates over the level curves $F_a(\bm z,s)=y$ in $D$. Since $\mathrm{d}A_0=\cos y\,\mathrm{d}s\,\mathrm{d}y$, the kernel of $A_aA_a^{\ast}$ relative to $\mathrm{d}\sigma(\bm w)$ is
    \begin{displaymath}
        K_a(\bm z,\bm w)=\int_J
        \frac{b_a(\bm z,s)b_a(\bm w,s)}{\cos F_a(\bm z,s)}
        \delta_{\mathrm D}(F_a(\bm z,s)-F_a(\bm w,s))\,\mathrm{d}s,
    \end{displaymath}
    where $\delta_{\mathrm D}$ is the one-dimensional Dirac distribution.

    Integrating $\bm L_a$ along the segment from $\bm w$ to $\bm z$ gives
    \begin{displaymath}
        \begin{aligned}
            F_a(\bm z,s)-F_a(\bm w,s)
            &=(\bm z-\bm w)\cdot\bm V_a(\bm z,\bm w,s),\\
            \bm V_a(\bm z,\bm w,s)
            &=\int_0^1\bm L_a(\bm w+t(\bm z-\bm w),s)\,\mathrm{d}t.
        \end{aligned}
    \end{displaymath}
    By convexity of $D$, the same $C^1(J)$ bound holds for $\bm V_a(\bm z,\bm w,\cdot)-\bm\ell$ on all of $D\times D$, including off the diagonal.

    The Fourier representation of the one-dimensional Dirac distribution gives
    \begin{displaymath}
        \delta_{\mathrm D}(F_a(\bm z,s)-F_a(\bm w,s))
        =\frac{1}{2\pi}\int_{\mathbb R}
        \mathrm{e}^{i\vartheta(\bm z-\bm w)\cdot\bm V_a(\bm z,\bm w,s)}\,\mathrm{d}\vartheta,
    \end{displaymath}
    where $\vartheta$ is the Fourier variable. Choose a cutoff $\eta_0\in C_c^\infty(\mathbb R)$ which equals one for $|\vartheta|\le 1$ and vanishes for $|\vartheta|\ge 2$. Split the integral using the cutoffs $\eta_0(\vartheta)$ and $1-\eta_0(\vartheta)$.

    For the term with cutoff $\eta_0(\vartheta)$, the integrand is supported in $J\times[-2,2]$, so we can differentiate under the integral. Differentiating the exponential with respect to $z_j$ produces the factor $i\vartheta\,\partial_{z_j}F_a(\bm z,s)$. Since $|\vartheta|\le 2$, the tame estimates for $F_a$ and the integral weight give the required $C^r$ bounds for this smooth kernel and its parameter derivatives.

    For the term with cutoff $1-\eta_0(\vartheta)$, set $\bm\xi=\vartheta\bm V_a(\bm z,\bm w,s)$. Choose a finite nonnegative partition of unity on $\supp\rho$ subordinate to open subintervals of $J$ of length less than $\pi$, with each cutoff supported in the interior of its interval. The angle $\alpha_a$ of $\bm V_a$ can be chosen uniformly close to $s$, and $\partial_s\alpha_a=\det(\bm V_a,\partial_s\bm V_a)/|\bm V_a|^2$ is uniformly close to $1$. After shrinking the neighborhoods if necessary, we can recover $s$ on each branch, for either sign of $\vartheta$, from $\operatorname{sgn}(\vartheta)\bm\xi/|\bm\xi|$, and $|\vartheta|=|\bm\xi|/|\bm V_a|$. On each branch the inverse is defined on a fixed angular interval containing the directions of its cutoff for all $\bm z,\bm w$ and $a$ under consideration. The lower bound for $\partial_s\alpha_a$, the flow estimates of Section~\ref{sec:geometry}, and tame inversion \cite[Part~II, Section~2.3]{Hamilton1982} give smooth tame dependence of this inverse on $a$.

    On each part of the partition, $\partial_s\bm\xi=\vartheta\partial_s\bm V_a$ and $\partial_\vartheta\bm\xi=\bm V_a$, so the absolute Jacobian is $|\vartheta|\,|\det(\bm V_a,\partial_s\bm V_a)|$. Substituting $|\vartheta|=|\bm\xi|/|\bm V_a|$ gives
    \begin{displaymath}
        \mathrm{d}s\,\mathrm{d}\vartheta=\frac{|\bm V_a|}{|\det(\bm V_a,\partial_s\bm V_a)|}\frac{\mathrm{d}\bm\xi}{|\bm\xi|}.
    \end{displaymath}
    The same phase $(\bm z-\bm w)\cdot\bm\xi$ holds for all branches. Summing their contributions, we can write the kernel with cutoff $1-\eta_0(\vartheta)$ in the section coordinates as
    \begin{displaymath}
        \frac{1}{(2\pi)^2}\int_{\mathbb R^2}
        \mathrm{e}^{i(\bm z-\bm w)\cdot\bm\xi}
        q_a(\bm z,\bm w,\bm\xi)\,\mathrm{d}\bm\xi,
    \end{displaymath}
    where $q_a$ is the sum of the branch amplitudes, extended by zero across the edges of their angular supports. It vanishes near $\bm\xi=0$. For large $|\bm\xi|$ the cutoff $1-\eta_0$ equals one and each branch is $|\bm\xi|^{-1}$ times a smooth function of $(\bm z,\bm w,\bm\xi/|\bm\xi|)$. Thus $q_a$ is a classical amplitude of order $-1$. Together with the smooth low-frequency kernel this gives a classical pseudodifferential operator on $D$.

    To compute the principal symbol at any given point of $D$, take spatial cutoffs equal to one near that point. The symbol of order $-1$ is the leading amplitude at $\bm w=\bm z$, where $\bm V_a=\bm L_a$. Summing the partition functions, each solution of $[\bm L_a(\bm z,s)]=[\bm\xi]$ in $\supp\rho$ contributes, up to a fixed positive normalization,
    \begin{displaymath}
        \frac{b_a(\bm z,s)^2}{\cos F_a(\bm z,s)}
        \frac{|\bm L_a(\bm z,s)|}{|\det(\bm L_a(\bm z,s),\partial_s\bm L_a(\bm z,s))|}
        |\bm\xi|^{-1}.
    \end{displaymath}
    Every term is nonnegative, and the direction coverage in Section~\ref{sec:geometry} gives at least one solution in $I$. There $b_a$ is bounded below uniformly, while $|\bm L_a|$, $\cos F_a$, and $\det(\bm L_a,\partial_s\bm L_a)$ are uniformly close to $1$. This proves \eqref{lin:elliptic}.
\end{proof}

To construct a local right inverse for $A_a$ in Section~\ref{sec:realization}, we need symbol estimates for $A_aA_a^\ast$ with a derivative loss independent of the number of base derivatives.

\begin{lemma}\label{lin:tame-symbols}
    Fix a compact localization of $A_aA_a^{\ast}$ in the section coordinates and let $p_a$ be its exact left symbol. For every nonnegative integer $j$ and every parameter $a_\ast$ in the neighborhood of Lemma~\ref{lin:normal}, there are a neighborhood of $a_\ast$ and nonnegative integers $b,\ell$ such that, for every $a$ in that neighborhood, every integer $r\ge b$, and all $k_1,\ldots,k_j\in C^\infty(S^2)$,
    \begin{equation}\label{lin:symbol-tame}
        \begin{aligned}
            |D_a^jp_a[k_1,\ldots,k_j]|_{r,-1;0}\le C_{r,j}&\left((1+\|a\|_{C^{r+\ell}})\prod_{i=1}^j\|k_i\|_{C^{b+\ell}}\right.\\
                                                          &\left.+\sum_{i=1}^j\|k_i\|_{C^{r+\ell}}\prod_{\substack{1\le m\le j\\m\ne i}}\|k_m\|_{C^{b+\ell}}\right).
        \end{aligned}
    \end{equation}
    Here $D_a^j$ denotes the $j$th derivative with respect to $a$. The neighborhood and the integers $b,\ell$ are independent of $r$, and $C_{r,j}$ is uniform for $a$ in the chosen neighborhood.
\end{lemma}

\begin{proof}
    Use the amplitude $q_a$ and the low-frequency kernel constructed in Lemma~\ref{lin:normal}, with the fixed spatial cutoffs. For large $|\bm\xi|$, the angular coefficients of $|\bm\xi|q_a$ depend smoothly and tamely on $a$; on the remaining bounded annulus the same is true of the branch formulas with cutoff. The tame product and composition estimates therefore give the right-hand side of \eqref{lin:symbol-tame} for $|D_a^jq_a[k_1,\ldots,k_j]|_{r,-1;0}$, with the high norm falling on $a$ or on one of the $k_i$. The compact low-frequency integral gives the same tame bounds in the $C^r$ kernel norms.

    Extend the localized kernel by zero in the section coordinates. Denote by $p_{a,1-\eta_0}(\bm z,\bm\xi)$ the left symbol of the term with cutoff $1-\eta_0(\vartheta)$, defined by requiring that substitution of $p_{a,1-\eta_0}(\bm z,\bm\xi)$ for $q_a(\bm z,\bm w,\bm\xi)$ in the oscillatory integral for the high-frequency kernel give the same distribution kernel. The amplitude reduction formula \cite[Section~18.1]{Hormander2007} gives
    \begin{displaymath}
        p_{a,1-\eta_0}(\bm z,\bm\xi)
        =\frac{1}{(2\pi)^2}\operatorname{Os}\!\iint\mathrm{e}^{-i\bm y\cdot\bm\eta}q_a(\bm z,\bm z+\bm y,\bm\xi+\bm\eta)\,\mathrm{d}\bm y\,\mathrm{d}\bm\eta,
    \end{displaymath}
    where $\operatorname{Os}$ denotes the oscillatory integral. The localization keeps $\bm y$ in a fixed compact set. Since $\bm w=\bm z+\bm y$, each $z_j$ derivative acts on the amplitude as $\partial_{z_j}+\partial_{w_j}$ and each $y_j$ derivative as $\partial_{w_j}$.

    Integrating by parts in $\bm y$ using
    \begin{displaymath}
        (1-\Delta_{\bm y})^2\mathrm{e}^{-i\bm y\cdot\bm\eta}=(1+|\bm\eta|^2)^2\mathrm{e}^{-i\bm y\cdot\bm\eta}
    \end{displaymath}
    costs at most four additional $\bm w$ derivatives. By Peetre's inequality \cite[Lemma~21.5]{Wong2014},
    \begin{displaymath}
        (1+|\bm\xi+\bm\eta|^2)^{-1/2}\le C(1+|\bm\xi|^2)^{-1/2}(1+|\bm\eta|^2)^{1/2}.
    \end{displaymath}
    The remaining weight $(1+|\bm\eta|^2)^{-3/2}$ is integrable on $\mathbb R^2$, so
    \begin{displaymath}
        |p_{a,1-\eta_0}|_{r,-1;0}\le C_r|q_a|_{r+4,-1;0}.
    \end{displaymath}
    The reduction is linear and independent of $a$, so the estimate holds after any number of parameter derivatives.

    Let $K_{a,\eta_0}$ denote the localized kernel of the term with cutoff $\eta_0(\vartheta)$. Its left symbol is
    \begin{displaymath}
        p_{a,\eta_0}(\bm z,\bm\xi)=\int_{\mathbb R^2}\mathrm{e}^{i\bm y\cdot\bm\xi}K_{a,\eta_0}(\bm z,\bm z+\bm y)\,\mathrm{d}\bm y.
    \end{displaymath}
    Integration by parts with $(1-\Delta_{\bm y})^2$ gives decay $(1+|\bm\xi|^2)^{-2}$ and hence $|p_{a,\eta_0}|_{r,-1;0}\le C_r\|K_{a,\eta_0}\|_{C^{r+4}}$, also after parameter differentiation. These bounds also give continuity of $a\mapsto p_a$ in $|\cdot|_{r,-1;0}$ for each fixed $r$, since the localized angular coefficients and the low-frequency kernel depend continuously on $a$ in the required finite norms. Adding the two estimates and absorbing the four derivatives into $\ell$ proves \eqref{lin:symbol-tame}.
\end{proof}

To realize the first variation in Lemma~\ref{lin:variation} for every prescribed $h$ on a fixed smaller disk, we seek a closed disk $D_1\subset D$ and a linear operator $R_a:C^\infty(D_1)\to C^\infty(S^2)$ such that
\begin{displaymath}
    (A_aR_a h)|_{D_1}=h,\qquad h\in C^\infty(D_1).
\end{displaymath}

To construct an invertible elliptic operator at $a=0$, we embed the coordinate disk $D$ in the flat torus $Z=\mathbb R^2/(2\pi\mathbb Z)^2$, on which the flat measure agrees with $\mathrm{d}\sigma$ on $D$. Write $\Delta_Z=\partial_{z_1}^2+\partial_{z_2}^2$ and $\Lambda=(1-\Delta_Z)^{1/2}$. Denote by $H^r(Z)$ the space of distributions $u$ for which
\begin{displaymath}
    \|u\|_{H^r(Z)}^2=\sum_{\bm k\in\mathbb Z^2}(1+|\bm k|^2)^r|\widehat u(\bm k)|^2<\infty,\qquad r\in\mathbb R,
\end{displaymath}
where $\widehat u(\bm k)$ denotes the Fourier coefficient in the basis $(2\pi)^{-1}\mathrm{e}^{i\bm k\cdot\bm z}$ of $L^2(Z,\mathrm{d}\bm z)$. In this basis $\Lambda$ has multiplier $(1+|\bm k|^2)^{1/2}$.

Choose a real-valued $\psi\in C_c^\infty(D)$ equal to one near $\bm z_0$, and extend the localized operator $\psi A_aA_a^\ast\psi$ by zero to $Z$. Choose radii $r_j\downarrow0$ such that $\psi=1$ on a neighborhood of $\overline B_{r_1}(\bm z_0)$. For each $j$, take a smooth real-valued function $\beta_j$ on $Z$ whose zero set is exactly $\overline B_{r_j}(\bm z_0)$, and put
\begin{displaymath}
    N_0^{(j)}=\psi A_0A_0^\ast\psi+\beta_j\Lambda^{-1}\beta_j.
\end{displaymath}
Both terms are self-adjoint and nonnegative. Where $\beta_j\ne0$, the second term has positive principal symbol $\beta_j^2|\bm\xi|^{-1}$. Where $\beta_j=0$, we have $\psi=1$, and Lemma~\ref{lin:normal} gives a positive principal symbol for the first term. Thus $N_0^{(j)}$ is elliptic of order $-1$ on $Z$, and its distributional kernel is finite-dimensional and consists of smooth functions \cite[Section~19.2]{Hormander2007}.

For smooth $u$, we have
\begin{displaymath}
    \langle N_0^{(j)}u,u\rangle_{L^2(Z)}
    =\|A_0^\ast(\psi u)\|_{L^2(S^2,\mathrm{d}A_0)}^2
    +\|\Lambda^{-1/2}(\beta_j u)\|_{L^2(Z)}^2.
\end{displaymath}
Since $\Lambda^{-1/2}$ is injective, it follows that
\begin{displaymath}
    \ker N_0^{(j)}
    =\{u\in C^\infty(Z): A_0^\ast(\psi u)=0,\ \supp u\subset\overline B_{r_j}(\bm z_0)\}.
\end{displaymath}
These kernels form a decreasing sequence of subspaces of the finite-dimensional space $\ker N_0^{(1)}$ and therefore eventually stabilize. Their intersection is zero, since a smooth function supported at $\bm z_0$ vanishes. Hence $\ker N_0^{(j)}=\{0\}$ for some $j$.

Fix $\beta=\beta_j$ for such an index and define
\begin{equation}\label{anal:completed}
    N_a=\psi A_aA_a^\ast\psi+\beta\Lambda^{-1}\beta.
\end{equation}
By Lemma~\ref{lin:normal}, the same principal symbol calculation gives ellipticity of $N_a$ for every $a$ in the parameter neighborhood. At $a=0$, the operator is self-adjoint and has trivial kernel. The elliptic Fredholm alternative \cite[Section~19.2]{Hormander2007} therefore gives a bounded inverse
\begin{equation}\label{anal:reference-inverse}
    G_0=N_0^{-1}:H^{r+1}(Z)\longrightarrow H^r(Z),\qquad r\in\mathbb R.
\end{equation}

\section{Realization by Conformal Metrics}\label{sec:realization}
Given a smooth symplectic map $f$ sufficiently $C^\infty$-close to the identity on a disk in the section $\Sigma$, we can construct a conformal perturbation $g_a$ of $g_0$ whose first return map agrees with $f$ on a smaller section disk.

On the flat torus $Z$, we use the completed operator $N_a$ from \eqref{anal:completed} and the inverse $G_0=N_0^{-1}$ from \eqref{anal:reference-inverse}. We take Sobolev norms on $Z$ and $C^r$ norms of $a$ and its variations on $S^2$.

\begin{lemma}\label{lem:tame-inverse}
    There exist nonnegative integers $b,\ell,K$ and $\varepsilon>0$ such that, on the neighborhood
    \begin{displaymath}
        \mathcal V=\{a\in C^\infty(S^2):\|a\|_{C^K}<\varepsilon\},
    \end{displaymath}
    the operator $N_a:H^r(Z)\to H^{r+1}(Z)$ remains invertible for every integer $r\ge b$. Its inverse $G_a=N_a^{-1}$ satisfies
    \begin{equation}\label{anal:inverse-bound}
        \|G_af\|_{H^r}\le C_r\left(\|f\|_{H^{r+1}}+\|a\|_{C^{r+\ell}}\|f\|_{H^{b+1}}\right), \qquad f\in H^{r+1}(Z),
    \end{equation}
    with $C_r$ independent of $a\in\mathcal V$. The map $(a,f)\mapsto G_af$ is smooth tame from $\mathcal V\times C^\infty(Z)$ to $C^\infty(Z)$.
\end{lemma}

\begin{proof}
    Set $B_a=(N_a-N_0)G_0$ and $Q_a=(N_a-N_0)\Lambda$. Then $N_a=(\Id+B_a)N_0$ and $B_a=Q_a(\Lambda^{-1}G_0)$. For an operator $M$ with matrix $(M_{\bm j,\bm k})$ in the Fourier basis of $Z$, write
    \begin{displaymath}
        |M|_s^2=\sum_{\bm n\in\mathbb Z^2}(1+|\bm n|^2)^s\sup_{\bm k\in\mathbb Z^2}|M_{\bm k+\bm n,\bm k}|^2.
    \end{displaymath}

    Let $p_a$ be the exact left symbol of $\psi A_aA_a^{\ast}\psi$ from~\Cref{lin:tame-symbols}. For the normalized Fourier basis function $e_{\bm k}(\bm z)=(2\pi)^{-1}e^{i\bm k\cdot\bm z}$ on $Z$, the left symbol formula gives
    \begin{displaymath}
        (\psi A_aA_a^{\ast}\psi)e_{\bm k}(\bm z)=p_a(\bm z,\bm k)e_{\bm k}(\bm z).
    \end{displaymath}
    Since $\Lambda e_{\bm k}=(1+|\bm k|^2)^{1/2}e_{\bm k}$ and the term $\beta\Lambda^{-1}\beta$ cancels in $N_a-N_0$, we obtain
    \begin{displaymath}
        Q_ae_{\bm k}(\bm z)=(1+|\bm k|^2)^{1/2}(p_a-p_0)(\bm z,\bm k)e_{\bm k}(\bm z).
    \end{displaymath}
    Taking the Fourier coefficient at $\bm k+\bm n$ gives the matrix entry
    \begin{displaymath}
        (Q_a)_{\bm k+\bm n,\bm k}=\frac{(1+|\bm k|^2)^{1/2}}{(2\pi)^2}\int_Z(p_a-p_0)(\bm z,\bm k)e^{-i\bm n\cdot\bm z}\,\mathrm{d}\bm z.
    \end{displaymath}

    Fix an integer $s\ge0$. When $\bm n\ne0$, choose $j$ with $|n_j|\ge|\bm n|/\sqrt{2}$. Integrating by parts $s+2$ times replaces $p_a-p_0$ in the integral by $(in_j)^{-(s+2)}\partial_{z_j}^{s+2}(p_a-p_0)$. When $\bm n=0$, we can estimate the integral directly. In both cases, the order $-1$ weight in \eqref{eq:symbol-seminorms} accounts for the factor $(1+|\bm k|^2)^{1/2}$, giving
    \begin{displaymath}
        \sup_{\bm k}|(Q_a)_{\bm k+\bm n,\bm k}|\le C_s(1+|\bm n|^2)^{-(s+2)/2}|p_a-p_0|_{s+2,-1;0}.
    \end{displaymath}
    The last index is zero because we only take derivatives in $\bm z$. Summing up the squares of the above bound,
    \begin{displaymath}
        |Q_a|_s^2\le C_s|p_a-p_0|_{s+2,-1;0}^2\sum_{\bm n\in\mathbb Z^2}(1+|\bm n|^2)^{-2}\le C'_s|p_a-p_0|_{s+2,-1;0}^2.
    \end{displaymath}

    Apply Lemma~\ref{lin:tame-symbols} with $j=0$ and $a_\ast=0$. On the resulting fixed neighborhood, choose an integer $b$ sufficiently large for that estimate and set $s_0=b+1>1$. By ellipticity and \eqref{anal:reference-inverse}, $\Lambda^{-1}G_0$ is a fixed operator of order zero, so the same integration by parts gives $|\Lambda^{-1}G_0|_s<\infty$ for every integer $s\ge0$. The matrix product estimate \cite[(2.8)]{BaldiBertiMontalto2014} and Lemma~\ref{lin:tame-symbols} therefore give
    \begin{displaymath}
        |B_a|_{r+1}\le C_r|p_a-p_0|_{r+3,-1;0}\le C'_r(1+\|a\|_{C^{r+\ell}}),\qquad r\ge b,
    \end{displaymath}
    for a nonnegative integer $\ell$ independent of $r$. At $r=b$, the first inequality and continuity of $a\mapsto p_a$ in the seminorm $|\cdot|_{b+3,-1;0}$ give $|B_a|_{s_0}\to0$ as $a\to0$. We may thus choose $K$ and $\varepsilon$ so that $|B_a|_{s_0}$ is sufficiently small throughout $\mathcal V$~\cite[Lemma~2.3]{BaldiBertiMontalto2014}.

    For each $a\in\mathcal V$, that lemma and the Sobolev estimate \cite[(2.12)]{BaldiBertiMontalto2014} give an inverse of $\Id+B_a$ on every $H^{r+1}(Z)$ with $r\ge b$, satisfying
    \begin{displaymath}
        \|(\Id+B_a)^{-1}f\|_{H^{r+1}}\le C_r\left(\|f\|_{H^{r+1}}+|B_a|_{r+1}\|f\|_{H^{b+1}}\right).
    \end{displaymath}
    Hence $G_a=G_0(\Id+B_a)^{-1}$ is the inverse of $N_a:H^r(Z)\to H^{r+1}(Z)$. Substituting the bound for $|B_a|_{r+1}$ and using $\|f\|_{H^{b+1}}\le\|f\|_{H^{r+1}}$ proves \eqref{anal:inverse-bound}.

    Applying the same Fourier estimates to the parameter derivatives in Lemma~\ref{lin:tame-symbols} shows that $(a,u)\mapsto N_au$ is smooth tame. By uniqueness, the Sobolev inverses agree on smooth data and define $G_a:C^\infty(Z)\to C^\infty(Z)$. Since $G_a=G_0(\Id+B_a)^{-1}$, the difference estimate \cite[(2.14)]{BaldiBertiMontalto2014} gives joint continuity of $(a,f)\mapsto G_af$. The Sobolev and $C^r$ gradings on $C^\infty(Z)$ are tamely equivalent, so \eqref{anal:inverse-bound} gives a local tame estimate for this map. Hamilton's theorem on inverses of linear families \cite[Part~II, Theorem~3.1.1]{Hamilton1982} then gives smooth tame dependence.
\end{proof}

Now choose a closed disk $D_1$ with a neighborhood contained in $\{\psi=1,\beta=0\}$. Let $C^\infty(D_1)$ be the space of functions smooth up to the boundary of $D_1$ with the usual $C^r$ grading. Seeley's extension theorem~\cite{Seeley1964} in fixed boundary charts gives a linear tame operator \cite[Part~II, Corollary~1.3.7]{Hamilton1982}
\begin{displaymath}
    E:C^\infty(D_1)\longrightarrow C^\infty(Z),\qquad (Eh)|_{D_1}=h.
\end{displaymath}
Define
\begin{equation}\label{anal:right-inverse}
    R_a h=A_a^{\ast}\psi G_aEh.
\end{equation}
Restricting $N_aG_aEh=Eh$ to $D_1$, where $\psi=1$ and $\beta=0$, gives
\begin{equation}\label{anal:exact-right-inverse}
    A_aR_ah=h\qquad\text{on }D_1.
\end{equation}

It remains to show that $(a,u)\mapsto A_a^{\ast}(\psi u)$ is smooth tame. Since $g_a$ is conformal to $g_0$, we can use a fixed $g_0$-orthonormal frame on the Fermi coordinate neighborhood to label covector directions by their angle $\theta$. On the region swept out before the first return, let $\bm z_a(x,\theta)$ be the point where the backward $g_a$-geodesic flow from $(x,\theta)$ meets the section. The first-return property makes the backward hitting point unique. Changing variables in the adjoint pairing gives
\begin{equation}\label{anal:adjoint}
    (A_a^{\ast}(\psi u))(x)=\int_0^{2\pi}\chi(x)(\psi u)(\bm z_a(x,\theta))w_a(x,\theta)\,\mathrm{d}\theta,
\end{equation}
where $\mathrm{d}\sigma\,\mathrm{d}t=w_a(x,\theta)\,\mathrm{d}A_0(x)\,\mathrm{d}\theta$. Since $\supp\psi$ is compactly contained in $D$ and $\rho$ vanishes near both ends of the return segment, we may shrink the parameter neighborhood so that the integrands are supported in a common compact subset of the domain of the backward flow coordinates. They therefore extend smoothly by zero. By transversality and the flow estimates of Section~\ref{sec:geometry}, the backward hitting point and the Jacobian density $w_a$ depend smoothly and tamely on $a$. Composition and integration in $\theta$ then give the smooth tame dependence on $(a,u)$ \cite[Part~II]{Hamilton1982}. Together with~\Cref{lem:tame-inverse}, this proves that $(a,h)\mapsto R_ah$ is smooth tame.

\begin{theorem}\label{thm:realization}
    There are fixed open disks $U\subset U_+\subset D$, each compactly contained in the next, with the following property. For every neighborhood $\mathcal A$ of $0$ in $C^\infty(S^2)$ there is a neighborhood $\mathcal W$ of the inclusion in $C^\infty(\overline{U_+},\Sigma)$ such that the following holds. If $f$ is symplectic near $\overline{U_+}$ and $f|_{\overline{U_+}}\in\mathcal W$, then for some $a\in\mathcal A$ the first return map of $g_a=e^{2a\chi}g_0$ satisfies $P_a=f$ on $U$.
\end{theorem}

\begin{proof}
    Take $D_1$ to be a round disk in the section coordinates, let $U=\operatorname{int}D_1$, and choose an open disk $U_+$ with $D_1\subset U_+$ and $\overline{U_+}\subset D$. In Darboux coordinates let $\mathcal F=C^\infty(D_1,\mathbb R^2)$ be the space of displacements from the inclusion. For $a$ near zero and $\bm u\in\mathcal F$ near zero, define
    \begin{equation}\label{anal:area-constraint}
        P(a)=P_a|_{D_1}-\Id,\qquad Q(\bm u)=(\Id+\bm u)^*\omega_\Sigma-\omega_\Sigma|_{D_1}.
    \end{equation}
    Thus $P$ maps a neighborhood of zero in $C^\infty(S^2)$ into $\mathcal F$, and $Q$ takes values in the space $\Omega^2(D_1)$ of smooth two-forms. These spaces are tame; for the spaces on the closed disk one may use the extension operator above componentwise. The map $P$ is smooth tame by Section~\ref{sec:geometry}, and $Q$ is smooth tame since its coefficient in Darboux coordinates is polynomial in the entries of $D\bm u$. We have $P(0)=0$ and $Q(P(a))=0$ since $P_a$ preserves $\omega_\Sigma$.

    Fix $F=P_a|_{D_1}$. For any $W\in\mathcal F$, viewed as a vector field along $F$, define the one-form $B_F W$ on $D_1$ by $(B_FW)(\bm v)=\omega_\Sigma(W,\mathrm{d}F[\bm v])$. The map $B_F$ is a pointwise isomorphism since $\mathrm{d}F$ is invertible. Differentiating the pullback of the closed form $\omega_\Sigma$ gives the first identity below. The second follows from Lemma~\ref{lin:variation} and the convention $\iota_{X_{-h}}\omega_\Sigma=\mathrm{d}h$:
    \begin{displaymath}
        DQ(P(a))[W]=\mathrm{d}(B_FW),\qquad B_FDP(a)[k]=\mathrm{d}(A_ak)|_{D_1}.
    \end{displaymath}
    Let $K_m:\Omega^m(D_1)\to\Omega^{m-1}(D_1)$, $m=1,2$, be the radial homotopy operators about the center $\bm c$ of $D_1$:
    \begin{displaymath}
        (K_m\eta)_{\bm z}=\int_0^1 t^{m-1}\eta_{\bm c+t(\bm z-\bm c)}(\bm z-\bm c,\,\cdot\,)\,\mathrm{d}t.
    \end{displaymath}
    The remaining $m-1$ arguments are identified by translation. The homotopy formula gives $\mathrm{d}K_1+K_2\mathrm{d}=\Id$ on one-forms. Define $V_P(a)W=R_a K_1 B_F W$ and $V_Q(a)\eta=B_F^{-1}K_2\eta$. By \eqref{anal:exact-right-inverse}, applying $B_F$ to the following identity reduces it to the homotopy formula for $B_F W$:
    \begin{equation}\label{anal:exact-splitting}
        DP(a)V_P(a)W+V_Q(a)DQ(P(a))[W]=W.
    \end{equation}
    In particular, $\operatorname{im}DP(a)=\ker DQ(P(a))$. The operators $K_m$ are fixed tame linear maps by their integral formula. Both $B_F$ and its inverse depend smoothly and tamely on $F$ by pointwise matrix operations on $\mathrm{d}F$. Together with the smooth tame dependence of $R_a$, this gives a smooth tame linear splitting in \eqref{anal:exact-splitting}.

    Restrict the domain of $P$ to an open neighborhood of zero contained in $\mathcal A$. Hamilton's Nash--Moser theorem for exact sequences \cite[Part~III, Theorem~3.1.1]{Hamilton1982} implies that its image contains a neighborhood of zero in $Q^{-1}(0)$. Restriction from $\overline{U_+}$ to $D_1$ is continuous, so for every sufficiently close symplectic $f$ the displacement $f|_{D_1}-\Id$ lies in this image. Thus some $a\in\mathcal A$ satisfies $P_a=f$ on $D_1$, in particular on $U$.
\end{proof}

In particular, for a sequence of symplectic maps satisfying $f_n\to\Id$ in $C^\infty$ on $\overline{U_+}$, for all sufficiently large $n$ the realizing parameters can be chosen so that $a_n\to0$ in $C^\infty(S^2)$. To see this, take a decreasing countable neighborhood basis $\mathcal A_j$ at zero and increasing indices $n_j$ such that each $f_n$ with $n\ge n_j$ can be realized in $\mathcal A_j$. For $n_j\le n<n_{j+1}$ choose $a_n\in\mathcal A_j$. Then $g_{a_n}\to g_0$ in $C^\infty$.

\section{Proof of the Main Theorem}\label{sec:entropy}

By~\Cref{thm:realization}, it suffices to choose $f$ arbitrarily close to the identity whose restriction to an invariant disk in $U$ has positive entropy for normalized area.

\begin{lemma}\label{lem:bt}
    Let $U$ and $U_+$ be coordinate disks with $\overline U\subset U_+$ and $\overline{U_+}\subset\Sigma$ compact. Fix a closed disk $\mathcal E\subset U$ of positive radius in the section coordinates. Every $C^\infty$ neighborhood of the identity among symplectic maps defined near $\overline{U_+}$ contains a map $f$ such that $f(\mathcal E)=\mathcal E$ and
    \begin{displaymath}
        h_{\nu_{\mathcal E}}(f|_{\mathcal E})>0,\qquad\nu_{\mathcal E}=\frac{\mathrm{d}\sigma|_{\mathcal E}}{\int_{\mathcal E}\mathrm{d}\sigma}.
    \end{displaymath}
\end{lemma}

\begin{proof}
    Let $\bm c$ and $r$ be the center and radius of $\mathcal E$ in the chosen Darboux coordinates. In the coordinates $\bm u=(\bm z-\bm c)/r$, the disk $\mathcal E$ is the closed unit disk and $\nu_{\mathcal E}$ is its normalized area measure.

    Applying the disk version of the Berger--Turaev theorem \cite[Theorem~A]{BT2019} with the boundary condition stated in \cite[Theorem~5.1]{BCI2023}, we obtain an area-preserving diffeomorphism of $\mathcal E$ arbitrarily $C^\infty$-close to the identity with positive entropy for $\nu_{\mathcal E}$. This diffeomorphism equals the identity near the boundary of $\mathcal E$, so its extension by the identity gives the required smooth symplectic map $f$.
\end{proof}

\begin{lemma}\label{lem:transfer}
    Let $\mathcal E\subset D$ be a measurable $P_a$-invariant set of positive section area, and let $\nu_{\mathcal E}$ be its normalized area measure. If $h_{\nu_{\mathcal E}}(P_a|_{\mathcal E})>0$, then $h_{\mu_{g_a}}(\phi_{g_a}^1)>0$.
\end{lemma}

\begin{proof}
    Let $\Omega$ be the union of the flow orbits through $\mathcal E$. Since $P_a(\mathcal E)=\mathcal E$ and $\tau_a$ is the first return time, every point of $\Omega$ has a unique representation $\phi_{g_a}^t(\bm z)$ with $\bm z\in\mathcal E$ and $0\le t<\tau_a(\bm z)$. At $t=\tau_a(\bm z)$ the orbit reaches $P_a(\bm z)$, where the next segment begins. Thus the flow on $\Omega$ is the suspension over $P_a|_{\mathcal E}$ with roof function $\tau_a|_{\mathcal E}$.

    The Reeb flow preserves the contact volume $\alpha_{g_a}\wedge\mathrm{d}\alpha_{g_a}$. Contracting this volume with the flow vector field gives $\mathrm{d}\alpha_{g_a}$, whose restriction to $\Sigma$ is the area form $\omega_\Sigma$. Hence in the coordinates $(\bm z,t)$ the normalized Liouville measure restricts to $\Omega$ as $V_{g_a}^{-1}\,\mathrm{d}\sigma\,\mathrm{d}t$.

    Let $\bar\tau=\int_{\mathcal E}\tau_a\,\mathrm{d}\nu_{\mathcal E}$ be the mean return time. By the return-time bounds of Section~\ref{sec:geometry}, $0<\bar\tau<\infty$. Integrating the volume in \eqref{eq:liouville} over the return segment above each point gives
    \begin{displaymath}
        \mu_{g_a}(\Omega)=\frac{1}{V_{g_a}}\int_{\mathcal E}\int_0^{\tau_a(\bm z)}\mathrm{d}t\,\mathrm{d}\sigma(\bm z)=\frac{\bar\tau}{V_{g_a}}\int_{\mathcal E}\mathrm{d}\sigma>0.
    \end{displaymath}
    Dividing the volume on the suspension by its total mass gives
    \begin{displaymath}
        \mathrm{d}\mu_\Omega=\frac{1}{\bar\tau}\,\mathrm{d}\nu_{\mathcal E}\,\mathrm{d}t, \qquad 0\le t<\tau_a(\bm z),
    \end{displaymath}
    where $\mu_\Omega$ is the normalized restriction of $\mu_{g_a}$ to $\Omega$.

    Abramov's formula \cite{Abramov1959} applies to this suspension for any invariant base probability measure \cite[Proposition~2.14]{IommiJordanTodd2015}. It gives
    \begin{displaymath}
        h_{\mu_\Omega}(\phi_{g_a}^1|_\Omega)
        =\frac{h_{\nu_{\mathcal E}}(P_a|_{\mathcal E})}{\bar\tau}>0.
    \end{displaymath}
    By~\cite[Section~9.8]{Rokhlin1967}, the invariant set $\Omega$ contributes $\mu_{g_a}(\Omega)\,h_{\mu_\Omega}(\phi_{g_a}^1|_\Omega)>0$ to the entropy of the time-one map. Hence $h_{\mu_{g_a}}(\phi_{g_a}^1)>0$.
\end{proof}

\begin{proof}[Proof of \cref{thm:A}]
    Let $\mathcal U$ be a $C^\infty$ neighborhood of the standard metric $g_0$. Since $K_{g_0}=1$, the Gaussian curvature of $g_a=e^{2a\chi}g_0$ is
    \begin{displaymath}
        K_{g_a}=e^{-2a\chi}\left(1-\Delta_{g_0}(a\chi)\right),\qquad \Delta_{g_0}=\operatorname{div}_{g_0}\nabla_{g_0}.
    \end{displaymath}
    As $\chi$ is fixed, $K_{g_a}>0$ whenever $a$ is sufficiently $C^2$-close to $0$. Choose a $C^\infty$ neighborhood $\mathcal V$ of $0$ such that $g_a\in\mathcal U$ and $K_{g_a}>0$ for any $a\in\mathcal{V}$.

    Fix the disks $U\subset U_+$ from \Cref{thm:realization} and a closed disk $\mathcal E\subset U$ of positive radius in the section coordinates. Apply \Cref{thm:realization} with the parameter neighborhood $\mathcal V$. In the resulting neighborhood of the identity, Lemma~\ref{lem:bt} gives a symplectic map $f$ such that $f(\mathcal E)=\mathcal E$ and $h_{\nu_{\mathcal E}}(f|_{\mathcal E})>0$. Choose $a\in\mathcal V$ realizing $f$ on $U$.

    Since $\mathcal E\subset U$, we have $P_a(\mathcal E)=\mathcal E$ and $P_a|_{\mathcal E}=f|_{\mathcal E}$. Hence $h_{\nu_{\mathcal E}}(P_a|_{\mathcal E})>0$, and Lemma~\ref{lem:transfer} gives $h_{\mu_{g_a}}(\phi_{g_a}^1)>0$. The metric $g_a\in\mathcal U$ therefore has the required properties.
\end{proof}

\section*{Acknowledgments}
Fei Liu is partially supported by the National Natural Science Foundation of China under Grant No.~12571179.

Ra\'ul Ures is partially supported by the National Natural Science Foundation of China under Grant No.~W2631008.

Yinghan Zhang is partially supported by the National Natural Science Foundation of China under Grant No.~12101370 and the Natural Science Foundation of Shandong Province under Grant ZR2020QA020.
\printbibliography
\end{document}